\documentclass[11pt,a4paper]{article}
\usepackage[T1]{fontenc}
\usepackage{lmodern}
\usepackage[margin=2.65cm]{geometry}
\usepackage{amsmath,amssymb,amsthm,mathtools}
\usepackage{microtype}
\usepackage{indentfirst}
\usepackage[colorlinks=true,linkcolor=blue,citecolor=blue,urlcolor=blue]{hyperref}
\usepackage{enumitem}
\setlist{nosep}
\newtheorem{theorem}{Theorem}[section]
\newtheorem{proposition}[theorem]{Proposition}
\newtheorem{lemma}[theorem]{Lemma}
\newtheorem{corollary}[theorem]{Corollary}
\theoremstyle{definition}
\newtheorem{definition}[theorem]{Definition}
\newtheorem{remark}[theorem]{Remark}
\newcommand{\R}{\mathbb R}
\newcommand{\E}{\mathbb E}
\newcommand{\Prob}{\mathbb P}
\newcommand{\Law}{\mathcal L}
\newcommand{\dd}{\,\mathrm d}
\newcommand{\norm}[1]{\left\|#1\right\|}
\newcommand{\esssup}{\operatorname*{ess\,sup}}
\DeclareMathOperator{\diver}{div}
\title{Global Strong Well-Posedness of a Memory-Type\\McKean-Vlasov Equation Associated with the\\Two-Dimensional Indirect-Signal Keller-Segel Model}
\author{%
Zehu Yu \quad Hongjun Gao$^{\ast}$\\[0.5em]
\small School of Mathematics, Southeast University,\\
\small Nanjing 211189, P. R. China\\[0.3em]
\small \href{mailto:yuzehu98@163.com}{\texttt{yuzehu98@163.com}}
\quad
\href{mailto:hjgao@seu.edu.cn}{\texttt{hjgao@seu.edu.cn}}%
}
\date{}
\begin{document}
\maketitle
\begingroup
\renewcommand{\thefootnote}{}
\footnotetext{$^{\ast}$ Corresponding author.}
\endgroup
\begin{abstract}
We study a singular McKean-Vlasov equation with memory arising from indirect
signal production in the Keller-Segel model on the whole plane.
For a continuous, bounded initial
probability density, based on the estimates for the memory drift term and the well-established deterministic theory, e.g., Xiang and Yang (2025) \cite{2025-JEE-XiangYang}, we prove global strong existence and uniqueness for arbitrary
chemotactic sensitivity $\chi>0$ which is different from McKean-Vlasov equation associated the classical Keller-Segel model. 
We also establish stability of the densities and trajectories with respect
to the initial data.
\end{abstract}

 

\section{Introduction}

Chemotaxis is the directed movement of cells in response to a chemical
gradient. The classical Keller--Segel model,
\begin{equation}\label{eq:classical_keller_segel}
\begin{cases}
u_t=\Delta u-\chi\nabla\cdot(u\nabla v),\\
\tau v_t=\Delta v-\alpha v+u,
\end{cases}
\end{equation}
 where $\tau\in\{0,1\}$, introduced to explain slime-mould
aggregation, describes how random cell motion competes with attraction
towards a signal generated by the population \cite{KS1970, 1992-TAMS-JaegerLuckhaus}.
Indirect signal-production Keller-Segel system
\begin{equation}\label{eq:indirect_keller_segel}
\left\{\begin{array}{l}
u_t=\Delta u-\chi\nabla \cdot(u \nabla v), \\
0=\Delta v+w, \\
\tau w_t+\delta w=u
\end{array}\right.
\end{equation} 
introduces an intermediate field that is generated by the cells and subsequently drives the chemical signal \cite{2013-BoMB-StrohmTysonPowell,2017-JEMSJ-TaoWinkler,2025-JEE-XiangYang}.
The production of signal of the indirect production model \eqref{eq:indirect_keller_segel} needs information about the past cell distribution. At the level of individual trajectories, this mechanism
leads naturally to a McKean--Vlasov equation with memory, i.e. the drift depends
on the history of the marginal laws.

The distinction about the deterministic systems \eqref{eq:classical_keller_segel} and \eqref{eq:indirect_keller_segel} between direct and indirect signal production is particularly
important in two dimensions. The classical Keller--Segel model \eqref{eq:classical_keller_segel} exhibits
a critical-mass phenomenon: solutions with total mass below $8\pi$
exist globally under the corresponding initial-data assumptions
\cite{2016-FE-NagaiOgawa,2008-CMS-CalvezCorrias,2013-CVPDE-Mizoguchi},
whereas solutions with mass above $8\pi$ may blow up in finite time
\cite{2006-EJDE-BlanchetDolbeaultPerthame,2013-CVPDE-Mizoguchi}.
For sensitivity $\chi$ and mass $M$, the corresponding critical quantity
is $\chi M$; with probability-density normalization $M=1$, the threshold
is therefore expressed in terms of $\chi$.
Like the classical Keller--Segel equation, indirect signal-production
system \eqref{eq:indirect_keller_segel} also exhibits a critical-mass phenomenon. However, in the supercritical regime,
solutions may blow up in infinite time while remaining globally defined
and bounded on every finite time interval
\cite{2017-JEMSJ-TaoWinkler,2025-JEE-XiangYang}.

For the parabolic--parabolic model with direct signal
production, eliminating the chemical field yields a McKean--Vlasov
interaction with past marginal laws through a heat kernel.
In one dimension, Talay and Toma\v{s}evi\'{c} \cite{TT2020} proved global
well-posedness of this nonlinear stochastic Mckean--Vlaov equation and its
identification with the deterministic equation \eqref{eq:classical_keller_segel} for arbitrary model parameters. Jabir, Talay and Toma\v{s}evi\'{c}
\cite{JTT2018} established the well-posedness of the associated singular
non-Markovian particle system and propagation of chaos without smoothing
the interaction kernel. Thus, in one dimension, the classical Keller-Segel model \eqref{eq:classical_keller_segel} admits a global stochastic interpretation without a smallness restriction on the sensitivity.

In two dimensions, the singular interaction requires a more restrictive
analysis. For the parabolic--parabolic classical Keller-Segel model \eqref{eq:classical_keller_segel},
Toma\v{s}evi\'{c} \cite{Tom2021} constructed a martingale solution of the McKean--Vlasov
equation under smallness conditions involving the sensitivity and
the initial signal density. Fournier and Toma\v{s}evi\'{c} \cite{FT2023} constructed the
associated particle system and obtained subsequential convergence to a
nonlinear martingale problem under a sufficiently small sensitivity
assumption.
For the parabolic--elliptic Keller--Segel model \eqref{eq:classical_keller_segel},
Fournier and Jourdain \cite{2017-AAP-FournierJourdain} proved existence
of the associated particle system in the subcritical regime with the
finite-$N$ restriction $\chi\le8\pi(N-2)/(N-1)$. 
In the subcritical regime $\chi<8\pi$, Bresch, Jabin and Wang
\cite{2023-DMJ-BreschJabinWang} used a weighted relative entropy, formulated
as a modulated free energy, to establish propagation of chaos with
explicit convergence rates on the torus. Tardy \cite{2024-EJP-Tardy} obtained
subsequential weak convergence of the empirical measures on the whole
plane in both the subcritical and critical cases. In the supercritical regime $\chi>8\pi$, Fournier and Tardy \cite{2025-JEMSJ-FournierTardy} studied finite-time explosion and
characterized the collision and clustering dynamics near explosion.


\subsection{Main results}

Let
\begin{equation}\label{eq:kernel}
 G(x)=-\frac{1}{2\pi}\log|x|,\qquad
 K(x)=\nabla G(x)=-\frac{x}{2\pi|x|^2},\quad x\ne0.
\end{equation}
Consider the following Keller-Segel equations with indirect signal-production,
\begin{equation}\label{eq:pde}
 \partial_t \rho=\Delta \rho-\chi\diver(\rho K*w),\qquad
 \partial_t w=\rho-w,\qquad \rho(0)=\rho_0,\quad w(0)=0.
\end{equation}
Consequently,
\begin{equation}\label{eq:memory}
 w_t=\int_0^t e^{-(t-s)}\rho_s\dd s,\qquad b[\rho]_t:=\chi K*w_t=\chi \int_0^t e^{-(t-s)} K*\rho_s \dd s.
\end{equation}
Throughout this paper we assume $w_0=0$. A subscript $t$ denotes evaluation at time $t$, and time derivatives are written
as $\partial_t$. The associated stochastic Mckean-Vlasov equation is
\begin{equation}\label{eq:mv}
 X_t=X_0+\sqrt2 W_t+
 \chi\int_0^t\int_0^r e^{-(r-s)}(K*\rho_s)(X_r)\dd s\dd r,
 \qquad \Law(X_t)=\rho_t(x)\dd x.
\end{equation}
Throughout, let $(\Omega,\mathcal F,(\mathcal F_t)_{t\ge0},\Prob)$ be a
filtered probability space with a complete and right-continuous filtration.
Let $W$ be a standard two-dimensional Brownian motion with respect to
$(\mathcal F_t)$, and let $X_0$ be an $\mathcal F_0$-measurable, almost
surely finite random variable independent of $W$.

We impose initial conditions consistent with \cite{2025-JEE-XiangYang},
\begin{equation}\label{eq:data}
 \rho_0\in L^\infty(\R^2)\cap C^0(\R^2),\qquad \rho_0\ge0,\qquad
 \int_{\R^2}\rho_0\dd x=1.
\end{equation}
Nonnegativity and normalization imply $\rho_0\in L^1(\R^2)$.

\begin{definition}[Strong solutions]\label{def:class}
A solution of \eqref{eq:mv} is called strong if it has continuous paths,
satisfies the integral equation, and has measurable marginal probability
densities such that, for every $T<\infty$,
\begin{equation}\label{eq:admissible}
 \esssup_{0<t<T}\norm{\rho_t}_{\infty}<\infty,
\end{equation}
where $\|\cdot\|_{p}$ denotes $\|\cdot\|_{L^{p}(\mathbb{R}^2)}$. Their $L^1$ norms equal one. Pathwise uniqueness means that two strong
solutions on the same probability space with the same $X_0,W$ are
indistinguishable.
\end{definition}

As in the following Theorem \ref{thm:main}, for a continuous bounded initial probability density, we construct a global strong solution for the stochastic Mckean--Vlasov equation \eqref{eq:mv} of the two dimensional indirect signal production Keller-Segel equations \eqref{eq:indirect_keller_segel}, prove pathwise uniqueness within the class of solutions whose marginal densities are bounded on finite time intervals, and establish stability of both densities and trajectories. No smallness assumption on $\chi$ is imposed, which follows from that the deterministic theory in Proposition \ref{prop:pdeinput} provides a global deterministic density
with finite-time bounds for every $\chi>0$, and thus the established spatial log-Lipschitz constant for the memory drift from Lemma \ref{lem:memory} can be finite. 
We first solve the stochastic equation with the drift frozen along the deterministic density, identify its marginal laws by Fokker--Planck uniqueness in \cite[Theorem 5.3]{BRS2011}, and thus construct a global strong solution of \eqref{eq:mv}. Then we establish an upper bound for a Volterra inequality with the kernel $(t-s)^{-1/2}$ in Lemma \ref{lem:volterra-series}, arising from the heat semigroup theory, to prove nonlinear density uniqueness Lemma \ref{lem:nonlinear} and density stability Proposition \ref{prop:stability}. We use Lemma \ref{lem:nonlinear} to prove that any other strong solution of \eqref{eq:mv} with the same initial density has the same marginal density of the global strong solution constructed before. Thus we can use the property of the frozen stochastic equation, Lemma \ref{lem:frozen-uniqueness}, to prove the pathwise uniqueness. Last, the trajectory stability follows from the Bihari--Osgood inequality in Lemma \ref{lem:bihari}, and density stability Proposition \ref{prop:stability}.

\begin{theorem}[Global strong well-posedness]\label{thm:main}
Suppose \eqref{eq:data} holds, and let $\chi>0$ be arbitrary. Then,
\begin{enumerate}[label=(\roman*)]
\item For any prescribed initial random variable $X_0$ with law
$\rho_0(x)\dd x$ and Brownian motion $W$ independent of $X_0$, equation
\eqref{eq:mv} admits a global strong solution. The marginal density of this solution is exactly the
deterministic solution $\rho_t$ of \eqref{eq:pde}, and thus satisfies \eqref{eq:admissible}.
\item Pathwise uniqueness holds within the class of
Definition \ref{def:class}.
\item The drift is bounded on every finite time interval, and
$\sup_{t\le T}|X_t|<\infty$ almost surely. In particular, there is no
finite-time explosion. If additionally
$\int_{\R^2}|x|^2\rho_0(x)\dd x<\infty$, then
$\E\sup_{t\le T}|X_t|^2<\infty$.
\item Let $\widetilde\rho_0$ also satisfy \eqref{eq:data}. Denote the corresponding
solution and density by $\widetilde X$ and $\widetilde\rho$.
For each $T<\infty$, there is a constant $C_T<\infty$ such that
\[
 \esssup_{0<t<T}\norm{\rho_t-\widetilde\rho_t}_{\mathcal E}
 \le C_T\norm{\rho_0-\widetilde\rho_0}_{\mathcal E},
 \qquad \mathcal E=L^1(\R^2)\cap L^\infty(\R^2),
\]
where $\norm{f}_{\mathcal E}=\norm{f}_1+\norm{f}_\infty$.
If the two processes are coupled with the same Brownian motion, there are
constants $L_T,Q_T<\infty$ such that, almost surely,
\[
 \sup_{0\le t\le T}|X_t-\widetilde X_t|
 \le\Psi_{L_T,T}\left(
 |X_0-\widetilde X_0|+Q_T\norm{\rho_0-\widetilde\rho_0}_{\mathcal E}
 \right).
\]
Here $\Psi_{L,T}$ is the increasing stability modulus defined in
Lemma \ref{lem:pathstability}, with $\Psi_{L,T}(0)=0$ and
$\Psi_{L,T}(a)\to0$ as $a\downarrow0$.
The constants depend on $\chi,T$ and the finite-time density bounds of the
two solutions. Consequently, on families with finite-time uniform density bounds,
convergence of initial densities in $\mathcal E$ and convergence of coupled
initial random variables in probability (resp. almost surely)
imply convergence of trajectories in $C([0,T];\R^2)$ in probability
(resp. almost surely).
\end{enumerate}
\end{theorem}

\begin{remark}[The subcritical parabolic--elliptic Keller--Segel equation]\label{rem:classical-pe}
Let $0<\chi<8\pi$ and let $\rho_0$ satisfy \eqref{eq:data}.
If $u_0=\chi\rho_0$ satisfies the initial-data requirements of
\cite[Theorem 4]{2014-CPDE-CamposDolbeault}, the same method yields global
strong well-posedness of the McKean--Vlasov equation associated with the
classical parabolic--elliptic Keller--Segel model, within the class of
solutions whose marginal densities are bounded on every finite time interval.
\end{remark}

\subsection{Deterministic global existence as an external input}
We use the following deterministic global existence result.
\begin{proposition}\label{prop:pdeinput}
For initial data satisfying \eqref{eq:data} and any $\chi>0$, system
\eqref{eq:pde} has a global nonnegative classical solution
$$\left\{\begin{array}{l}\rho \in C\left([0,+\infty) ; L^1\left(\mathbb{R}^2\right) \cap L^{\infty}\left(\mathbb{R}^2\right)\right) \cap C^{2,1}\left(\mathbb{R}^2 \times(0,+\infty)\right),  \\ w \in C\left([0,+\infty) ; L^1\left(\mathbb{R}^2\right) \cap L^{\infty}\left(\mathbb{R}^2\right)\right) \cap C^{1,1}\left(\mathbb{R}^2 \times(0,+\infty)\right).\end{array}\right.$$
 It conserves mass and has
bounded densities on every finite time interval,
\begin{equation}\label{eq:inputbound}
 \norm{\rho_t}_1=1,\quad
 \sup_{0\le t\le T}\big(\norm{\rho_t}_{\infty}+\norm{w_t}_{\infty}\big)<\infty.
\end{equation}
\end{proposition}

\begin{proof}
	Let $u=\chi \rho$, then the equation \eqref{eq:pde} becomes into 
	$$
	\partial_t u=\Delta u- \diver\left(u ~K*\int_0^t e^{-(t-s)}u_s\dd s\right),
	$$ 
	which is consistent with the system in \cite{2025-JEE-XiangYang} with $w_0=0$ and initial mass $\chi$. Its global existence theorem requires no smallness of the initial mass and
therefore covers every $\chi>0$. 
\end{proof}

\section{Basic estimates for the memory drift}
Write $\mathcal E=L^1(\R^2)\cap L^\infty(\R^2)$ with
$\norm{f}_{\mathcal E}=\norm{f}_1+\norm{f}_\infty$.
 Define the Osgood modulus
\begin{equation}\label{eq:omega}
 \omega(r)=\begin{cases}0, &r=0, \\r(1-\log r),&0<r\le1,\\r,&r>1.\end{cases}
\end{equation}
It is continuous and nondecreasing, strictly positive on $(0,\infty)$ and
$\int_{0+}\dd r/\omega(r)=\infty$, which means  \(\lim_{\varepsilon\downarrow0}\int_\varepsilon^a \omega(r)^{-1}\,\mathrm dr=\infty\) for any fixed $a>0$.

We derive some basic estimates about the singular kernel in the following lemma.
\begin{lemma}\label{lem:kernel}
There is a constant $C$ such that, for every $f\in\mathcal E$,
\begin{align}
 \norm{K*f}_{\infty}&\le C\norm{f}_{\mathcal E},\label{eq:Kbound}\\
 |(K*f)(x)-(K*f)(y)|&\le C\norm{f}_{\mathcal E}\omega(|x-y|).
 \label{eq:loglip}
\end{align}
\end{lemma}
\begin{proof}
For every $x\in\R^2$, splitting at radius one gives
\begin{equation}\label{eq:kernel-absolute-bound}
 \begin{aligned}
 \int_{\R^2}|K(x-z)|\,|f(z)|\dd z
 &\le\norm{f}_\infty\int_{|\zeta|<1}\frac{\dd\zeta}{2\pi|\zeta|}
       +\frac1{2\pi}\norm{f}_1\\
 &=\norm{f}_\infty+\frac1{2\pi}\norm{f}_1
 \le\norm{f}_{\mathcal E}.
 \end{aligned}
\end{equation}
Thus $K*f$ is absolutely convergent at every point, and
\eqref{eq:kernel-absolute-bound} proves \eqref{eq:Kbound}.

For the spatial modulus, we use the classical Newtonian-kernel estimate
stated in \cite[Remark 2.1]{2018-CM-HoldingMiot},
\begin{equation}\label{eq:kernel-small-distance}
 \begin{aligned}
 |(K*f)(x)-(K*f)(y)|
 &\le\int_{\R^2}|K(x-z)-K(y-z)|\,|f(z)|\dd z\\
 &\le C\norm{f}_{\mathcal E}r(1-\log r)
 =C\norm{f}_{\mathcal E}\omega(r),\qquad 0<r\le1.
 \end{aligned}
\end{equation}
For $r>1$, \eqref{eq:Kbound} gives
\begin{equation}\label{eq:kernel-large-distance}
 |(K*f)(x)-(K*f)(y)|
 \le2\norm{K*f}_\infty
 \le C\norm{f}_{\mathcal E}
 \le C\norm{f}_{\mathcal E}\omega(r).
\end{equation}
For $r=0$, the difference vanishes. Together,
\eqref{eq:kernel-small-distance} and \eqref{eq:kernel-large-distance}
prove \eqref{eq:loglip}. Since $\omega(r)\to0$ as $r\downarrow0$,
this convolution representative is uniformly continuous.
\end{proof}

Based on the established estimates for the singular kernel in Lemma \ref{lem:kernel}, we have the following estimates about intermediate field and drift term.

\begin{lemma}[Estimates for the memory drift]\label{lem:memory}
Suppose $\rho$ satisfies \eqref{eq:admissible}. Set $w[\rho]_t=\int_0^t e^{-(t-s)}\rho_s\dd s$. Then
$\norm{w[\rho]_t}_1=1-e^{-t}$ and
\[
 \sup_{t\le T}\norm{w[\rho]_t}_\infty
 \le(1-e^{-T})\esssup_{s\le T}\norm{\rho_s}_\infty.
\]
The drift $b[\rho]=\chi K*w[\rho]$ is bounded and satisfies
$|b[\rho]_t(x)-b[\rho]_t(y)|\le L_T\omega(|x-y|)$ uniformly in finite time.
For two density curves, set
$D(t)=\norm{\rho_t-\widetilde\rho_t}_{\mathcal E}$. Then
\begin{equation}\label{eq:driftdiff}
 \norm{b[\rho]_t-b[\widetilde\rho]_t}_\infty
 \le C\chi\int_0^t e^{-(t-s)}D(s)\dd s.
\end{equation}
\end{lemma}
\begin{proof}
The first two conclusions about $w[\rho]_t$ follow from nonnegativity, Tonelli's theorem. The drift estimates follow from Lemma \ref{lem:kernel} and 
$$
\left(b[\rho]_t-b[\widetilde\rho]_t\right)(x)=\chi \int_0^t e^{-(t-s)} K* (\rho_s-\widetilde\rho_s)(x) \dd s.
$$
\end{proof}

\section{Strong solutions with a frozen drift and identification of marginals}

The log-Lipschitz modulus of the drift Lemma \ref{lem:memory} leads to nonlinear integral inequalities for path differences, for which we recall the following Bihari--Osgood inequality[Bihari's inequality and Osgood's criterion
{\cite{Bihari,Osgood}}] to establish convergence, pathwise uniqueness, and stability.

\begin{lemma}\label{lem:bihari}
Let $\ell\in L^1(0,T)$ be nonnegative,
let $\psi:[0,\infty)\to[0,\infty)$ be continuous and nondecreasing,
with $\psi(r)>0$ for $r>0$, and let $q\in C([0,T];[0,\infty))$ be nonnegative. Suppose $a>0$ and
\begin{equation*}
	 q(t)\le a+\int_0^t\ell(s)\psi(q(s))\dd s,
 \qquad 0\le t\le T.
\end{equation*}
Define the strictly increasing function
\[
 H(r)=\int_1^r\frac{\dd v}{\psi(v)},\qquad r>0.
\]
Then
\begin{equation}\label{eq:Bihari}
q(t)\le H^{-1}\left(H(a)+\int_0^t\ell(s)\dd s\right)	
\end{equation}
whenever the argument $H(a)+\int_0^t\ell(s)\dd s$ belongs to the range of $H$.
If, in addition, $\psi$ satisfies the Osgood condition
\[
 \int_{0^+}\frac{\dd r}{\psi(r)}=\infty,
\]
then the same integral inequality with $a=0$ implies $q\equiv0$.
Moreover, for fixed $\ell$ and $\psi$, the upper bound in \eqref{eq:Bihari} tends to zero
uniformly on $[0,T]$ as $a\downarrow0$.
\end{lemma}
\begin{proof}
For $a>0$, write $h(t)=a+\int_0^t\ell(s)\psi(q(s))\dd s$, which satisfies that $q\le h$ and $h\ge a>0$.
Monotonicity of $\psi$ gives,
\[
 h'(t)=\ell(t)\psi(q(t))\le\ell(t)\psi(h(t)),\qquad
 \frac{\mathrm d}{\mathrm dt}H(h(t))
 =\frac{h'(t)}{\psi(h(t))}\le\ell(t).
\]
Integration yields $H(h(t))\le H(a)+\int_0^t\ell(s)\dd s$.
Since $H$ is strictly increasing, application of its inverse and $q\le h$
prove the first assertion \eqref{eq:Bihari}.

Under the Osgood condition,
$H(a)\to-\infty$ as $a\downarrow0$. 
For sufficiently small $a$, $H(a)+\int_0^T\ell(s)\dd s$ belongs to the range of $H$, and
\begin{equation}\label{eq:bihari-zero-comparison}
 0\le q(t)\le H^{-1}(H(a)+\int_0^T\ell(s)\dd s),\qquad 0\le t\le T.
\end{equation}
Using that $H(a)\to-\infty$ as $a\downarrow0$ again, the right-hand side of \eqref{eq:bihari-zero-comparison} tends to zero.
\end{proof}

\begin{corollary}\label{cor:loglipcomparison}
Let $\omega$ be defined by \eqref{eq:omega}, let $L\ge0$, and suppose
$q\in C([0,T];[0,\infty))$ satisfies that $q\geq 0$ and
\[ 
 q(t)\le a+L\int_0^t\omega(q(s))\dd s,
 \qquad 0\le t\le T,
\]
for some $a\ge0$. If $a=0$, then $q\equiv0$.
If $0<a<\exp(1-e^{LT})$, then
\[
 q(t)\le\exp\left(1-(1-\log a)e^{-Lt}\right),\qquad
 \sup_{t\le T}q(t)\le e^{1-e^{-LT}}a^{e^{-LT}}.
\]
In particular, for fixed $L,T$, these bounds tend to zero as $a\downarrow0$.
\end{corollary}
\begin{proof}
Apply Lemma \ref{lem:bihari} with $\psi=\omega$ and $\ell\equiv L$.
Direct integration gives
\[
 H(r)=\int_1^r\frac{\dd v}{\omega(v)}
 =\begin{cases}
 -\log(1-\log r),&0<r\le1,\\
 \log r,&r\ge1.
 \end{cases}
\]
Thus $H$ maps $(0,\infty)$ bijectively onto $\R$ and
$H(r)\to-\infty$ as $r\downarrow0$, which verifies the Osgood condition.
If $a=0$, then $q\equiv0$ follows from Lemma \ref{lem:bihari}.
For $0<a<\exp(1-e^{LT})\leq 1$, we have
$1-\log a>e^{LT}$, hence
\[
 H(a)+Lt<-LT+Lt\le0,\qquad 0\le t\le T.
\]
On the negative half-line, $H^{-1}(z)=\exp(1-e^{-z})$.
Therefore Bihari's estimate gives
\[
 q(t)\le H^{-1}(H(a)+Lt)
 =\exp\left(1-(1-\log a)e^{-Lt}\right).
\]
Thus,
\[
 \sup_{t\le T}q(t)\le\exp\left(1-(1-\log a)e^{-LT}\right)
 =e^{1-e^{-LT}}a^{e^{-LT}}.
\]
Since $e^{-LT}>0$, the bound $e^{1-e^{-LT}}a^{e^{-LT}}$ tends to zero as $a\downarrow0$.
\end{proof}

\begin{theorem}[Strong well-posedness with a frozen drift]\label{lem:frozen}
Suppose the deterministic drift $b$ is measurable and satisfies on every finite time
interval,
\begin{equation}\label{eq:frozen_drift}
	\norm{b}_{L^\infty([0,T]\times\R^2)}\le B_T,\qquad
 |b_t(x)-b_t(y)|\le L_T\omega(|x-y|).
\end{equation}
Then $\dd Y_t=b_t(Y_t)\dd t+\sqrt2\dd W_t$ has a global strong solution
for any prescribed initial random variable and Brownian motion, with pathwise
uniqueness.
\end{theorem}
\begin{proof}
Fix $T<\infty$ and use the filtered probability space specified in Section~1.1,
with an $\mathcal F_0$-measurable, almost surely finite initial variable $Y_0$.
Lemma \ref{lem:frozen-mollification} supplies the mollified strong solutions
on the prescribed space, and Lemma \ref{lem:frozen-convergence} shows that
they converge to a strong solution on $[0,T]$.
Lemma \ref{lem:frozen-uniqueness} establishes pathwise uniqueness and
nonexplosion. 

Denote the strong solution of
\begin{equation}\label{eq:frozen-integer-interval}
 Y_t^{[N]}=Y_0+\sqrt2W_t+\int_0^t b_s(Y_s^{[N]})\dd s,
 \qquad 0\le t\le N,
\end{equation}
by $Y^{[N]}$.
For integers $M>N$, the restriction of $Y^{[M]}$ to $[0,N]$ solves \eqref{eq:frozen-integer-interval} with the same $Y_0,W$ as $Y^{[N]}$.
Lemma \ref{lem:frozen-uniqueness} therefore gives
\begin{equation}\label{eq:frozen-interval-compatibility}
 \Prob\bigl(Y_t^{[M]}=Y_t^{[N]}
       \text{ for every }t\in[0,N]\bigr)=1.
\end{equation}
Intersect the events in \eqref{eq:frozen-interval-compatibility} all integer pairs $M>N$. This countable intersection has probability one. Define
\begin{equation}\label{eq:frozen-global-patching}
 Y_t:=Y_t^{[N]},\qquad t\ge0,\quad N\ge\max\{1,\lceil t\rceil\}.
\end{equation}
\eqref{eq:frozen-interval-compatibility} makes this definition
independent of the choice of $N$. Thus
the asserted global strong solution is constructed.

\end{proof}

\begin{lemma}[Mollification of the frozen drift]\label{lem:frozen-mollification}
Fix $T<\infty$ and let $b$ satisfy \eqref{eq:frozen_drift}.
Its spatial mollifications $b^n=b*\eta_n$ are bounded, globally Lipschitz
in space for each fixed $n$, and retain the same log-Lipschitz modulus.
Moreover, $\sup_{t\le T,x}|b^n_t(x)-b_t(x)|\le\varepsilon_n$ with
$\varepsilon_n=L_T\omega(1/n)\to0$.
The mollified equations have strong solutions $Y^n$ driven by the same
prescribed $Y_0,W$.
\end{lemma}
\begin{proof}

Choose $\eta\in C_c^\infty(\R^2)$, $\eta\ge0$, $\int_{\mathbb{R}^2}\eta=1$, with
$\operatorname{supp}\eta\subset B(0,1)$, and set
$\eta_n(z)=n^2\eta(nz)$ and $b^n_t=b_t*\eta_n$.
Then $|b^n_t(x)|\le B_T$ and
\[
 |b^n_t(x)-b^n_t(y)|
 \le\int\eta_n(z)|b_t(x-z)-b_t(y-z)|\dd z
 \le L_T\omega(|x-y|).
\]
Differentiation of the mollifier yields that
$\norm{Db^n_t}_\infty\le CB_T\norm{\nabla\eta_n}_1<\infty$ for any fixed $n$.
Thus $b^n$ is globally Lipschitz in space. We invoke the standard strong
existence theorem for stochastic ODEs, and let $Y^n$ be the strong solution of the mollified equation
\[
 Y^n_t=Y_0+\sqrt2W_t+\int_0^t b^n_s(Y^n_s)\dd s.
\]
All solutions use the same initial random variable and Brownian motion.
Since the support radius of $\eta_n$ is $1/n$,
\begin{equation}\label{eq:frozen_diff_mollified_nonmolli.}
\begin{aligned}
 |b^n_t(x)-b_t(x)|
 &\le\int\eta_n(z)|b_t(x-z)-b_t(x)|\dd z\\
 &\le L_T\int\eta_n(z)\omega(|z|)\dd z
 \le L_T\omega(1/n):=\varepsilon_n \rightarrow0, \text{ as } n\rightarrow \infty,
\end{aligned}
\end{equation}
where the upper bound is uniform in space and finite time, and independent of the random paths.

\end{proof}

\begin{lemma}[Uniform convergence and identification of the limit]\label{lem:frozen-convergence}
Under the assumptions of Lemma \ref{lem:frozen-mollification}, the mollified
solutions $Y^n$ converge almost surely in $C([0,T];\R^2)$ to a strong
solution of the frozen equation $\dd Y_t=b_t(Y_t)\dd t+\sqrt2\dd W_t$.
\end{lemma}
\begin{proof}
Subtracting two mollified equations cancels the initial condition and the noise, and we have that
$$
Y^n_t-Y^m_t=\int_0^t b^n_s(Y^n_s)-b^m_s(Y^m_s)\dd s.
$$
Using \eqref{eq:frozen_drift}, \eqref{eq:frozen_diff_mollified_nonmolli.}, and the decomposition
\begin{align*}
 b^n_s(Y^n_s)-b^m_s(Y^m_s)
 ={}&[b^n_s(Y^n_s)-b_s(Y^n_s)]\\
 &+[b_s(Y^n_s)-b_s(Y^m_s)]
   +[b_s(Y^m_s)-b^m_s(Y^m_s)],
\end{align*}
we obtain
\[
 |Y^n_t-Y^m_t|\le t(\varepsilon_n+\varepsilon_m)
       +L_T\int_0^t\omega(|Y^n_s-Y^m_s|)\dd s.
\]
Set $q_{n,m}(t)=\sup_{0\le r\le t}|Y^n_r-Y^m_r|$. Taking the supremum and using
monotonicity of $\omega$ gives
\begin{equation}\label{eq:frozen-cauchy-integral}
 q_{n,m}(t)\le a_{n,m}+L_T\int_0^t\omega(q_{n,m}(s))\dd s,
 \qquad a_{n,m}:=T(\varepsilon_n+\varepsilon_m).
\end{equation}
If $L_T=0$, all mollified drifts coincide and so do their solutions.
Otherwise $a_{n,m}\to0$, and for sufficiently large $n,m$, Corollary \ref{cor:loglipcomparison} yields  that
\begin{equation}\label{eq:frozen-cauchy-bound}
 \sup_{t\le T}|Y^n_t-Y^m_t|
 \le e^{1-e^{-L_TT}}a_{n,m}^{e^{-L_TT}}\longrightarrow0.
\end{equation}
For every finite $L_T$, the exponent $e^{-L_TT}$ is strictly positive,
so the convergence in \eqref{eq:frozen-cauchy-bound} requires no smallness
of $L_T$. For the memory drift, $L_T$ may depend on $\chi$ and on the
deterministic density bound, but remains finite for each fixed $\chi,T$.

By \eqref{eq:frozen-cauchy-bound}, almost surely the entire sequence $\{Y^n_t\}_n$ therefore
converges in the complete space $C([0,T];\R^2)$, without extraction of a
subsequence or a tightness argument. Denote its uniform limit by $Y$.

Let $d_n=\sup_{t\le T}|Y^n_t-Y_t|\to0$. Using \eqref{eq:frozen_drift} and \eqref{eq:frozen_diff_mollified_nonmolli.} gives that
\[
 |b^n_s(Y^n_s)-b_s(Y_s)|= |b^n_s(Y^n_s)-b_s(Y^n_s)+b_s(Y^n_s)-b_s(Y_s)|\le\varepsilon_n+L_T\omega(d_n).
\]
Hence
\begin{equation}\label{eq:frozen-drift-integral-limit}
 \sup_{t\le T}\left|\int_0^t b^n_s(Y^n_s)\dd s-
                         \int_0^t b_s(Y_s)\dd s\right|
 \le T\bigl(\varepsilon_n+L_T\omega(d_n)\bigr)\longrightarrow0.
\end{equation}
Using \eqref{eq:frozen-drift-integral-limit} and uniform convergence of
$Y^n$ gives, simultaneously for all $t\in[0,T]$,
\begin{equation}\label{eq:frozen-limit-equation}
 Y_t=Y_0+\sqrt2W_t+\int_0^t b_s(Y_s)\dd s.
\end{equation}

The uniform limit has continuous paths and is adapted, since each $Y^n$
is adapted and the filtration is complete. It satisfies \eqref{eq:frozen-limit-equation} on the
original probability space with the prescribed Brownian motion, hence is
a strong solution.
\end{proof}

\begin{lemma}[Pathwise uniqueness and nonexplosion]\label{lem:frozen-uniqueness}
Let $b$ satisfy \eqref{eq:frozen_drift} on $[0,T]$. Two solutions with the
same $Y_0,W$ are indistinguishable on this interval. Every such solution
satisfies
\[
 \sup_{t\le T}|Y_t|\le |Y_0|+B_TT+\sqrt2\sup_{t\le T}|W_t|<\infty
 \quad\text{almost surely}.
\]
\end{lemma}
\begin{proof}

If $Y,\widetilde Y$ are two solutions with the same $Y_0,W$, their integral
equations give, with $q(t)=\sup_{r\le t}|Y_r-\widetilde Y_r|$,
\[
 q(t)\le L_T\int_0^t\omega(q(s))\dd s.
\]
Corollary \ref{cor:loglipcomparison} with $a=0$ yields $q\equiv0$, which yields that $Y$ and $\widetilde Y$ are indistinguishable.

Since Brownian paths are continuous and therefore bounded on $[0,T]$ almost surely, and $Y_0$ is almost surely finite, thus the upper bound of $\sup_{t\le T}|Y_t|$ follows from the boundedness of $b$.
\end{proof}

For identification of the frozen process, we use the distributional
uniqueness criterion in \cite[Theorem 5.3]{BRS2011} directly. 

\begin{proposition}[Identification of the marginal laws]\label{prop:identify}
Let $\rho,w$ be as in Proposition \ref{prop:pdeinput} and set $b_t=\chi K*w_t$.
Let $Y$ be the strong solution of the frozen equation constructed in Theorem \ref{lem:frozen}, with initial density $\rho_0$,
then $\Law(Y_t)=\rho_t(x)\dd x$ for every $t\ge0$.
\end{proposition}
\begin{proof}
The drift satisfies the hypotheses of Theorem \ref{lem:frozen}.
On a fixed $[0,T]$, boundedness verifies Novikov's condition:
\[
 \E\exp\left(\frac14\int_0^T|b_s(Y_s)|^2\dd s\right)
 \le\exp(B_T^2T/4)<\infty.
\]
Under the equivalent measure provided by Girsanov's theorem, $Y$ is a
Brownian diffusion with coefficient $\sqrt2$ and initial distribution $\rho_0$.
Equivalence of measures implies that for every $t>0$ the marginal law under
the original measure has an $L^1$ probability density $a_t$.
Applying It\^o's formula to $\varphi\in C_c^\infty(\R^2)$ and taking
expectations gives
\[
 \int\varphi a_t-\int\varphi \rho_0
 =\int_0^t\int(\Delta\varphi+b_s\cdot\nabla\varphi)a_s\dd x\dd s.
\]
Thus $a$ is a distributional solution of
$\partial_ta=\Delta a-\diver(ba)$ with initial density $\rho_0$.
The deterministic density $\rho$ solves the same frozen equation.
We apply \cite[Theorem 5.3]{BRS2011} directly. Its hypotheses hold with $A=I_2$: for either
$f=a$ or $f=\rho$, $\norm{f_t}_1=1$, and for any ball $U$ and $p>4$,
\begin{equation}\label{eq:frozen-fp-uniqueness-assumptions}
\begin{aligned}
 \int_0^T\int_U |b_s(x)|^p f_s(x)\dd x\dd s
 &\le T\norm{b}_{L^\infty((0,T)\times\R^2)}^p,\\
 \int_0^T\int_{\R^2}
 \left(\frac{|I_2|}{1+|x|^2}+\frac{|b_s(x)|}{1+|x|}\right)
 f_s(x)\dd x\dd s
 &\le T(|I_2|+\norm{b}_{L^\infty((0,T)\times\R^2)})<\infty,
\end{aligned}
\end{equation}
\cite[Theorem 5.3]{BRS2011}
and \eqref{eq:frozen-fp-uniqueness-assumptions} give $a=\rho$ almost
 everywhere, thus $\Law(Y_t)=\rho_t(x)\dd x$.

\end{proof}

 Combining Theorem \ref{lem:frozen} and Lemma \ref{prop:identify}, we construct a global strong solution of stochastic Mckean--Vlasov equation \eqref{eq:mv} as in Definition \ref{def:class}.

\section{Uniqueness and proof of the main theorem}
\subsection{Uniqueness of the density equation}
We begin with the heat semigroup estimate used to compare mild density solutions.
Let $P_t=e^{t\Delta}$, with heat kernel
$g_t(x)=(4\pi t)^{-1}\exp(-|x|^2/(4t))$.
For $q=1,\infty$, the estimate $\norm{\nabla g_t}_1\le Ct^{-1/2}$ implies
\begin{equation}\label{eq:heat}
 \norm{\diver P_tF}_q\le Ct^{-1/2}\norm{F}_q.
\end{equation}

To prove nonlinear uniqueness, we compare the mild density equations.
The heat kernel estimate \eqref{eq:heat} produces a Volterra inequality
with kernel $(t-s)^{-1/2}$. We first establish a comparison bound that
will imply uniqueness when the initial difference vanishes and will
also be used for density stability in Section~5.

\begin{lemma}\label{lem:volterra-series}
Let $T>0$ and $C'\ge0$. Let $D:[0,T]\to[0,\infty)$ be measurable
with $D\in L^\infty(0,T)$. Assume that
\begin{equation}\label{eq:volterra-series-assumption}
 D(t)\le D(0)+C'\int_0^t(t-s)^{-1/2}D(s)\dd s
\end{equation}
for almost every $t\in(0,T)$. Then
for almost every $t\in(0,T)$, 
\[
 \norm{D}_{L^\infty(0,T)}\le D(0)\sum_{j=0}^\infty
 \frac{(C'\sqrt\pi)^j T^{j/2}}{\Gamma(1+j/2)}<\infty.
\]
 
\end{lemma}
\begin{proof}
Set $k(t)=C't^{-1/2}$ for $t>0$ and define time convolution by
$(f*g)(t)=\int_0^t f(t-s)g(s)\dd s$.
Let $\mathbf1(t)=1$, $k^{*1}=k$, and
$k^{*(j+1)}=k*k^{*j}$. For convenience, write
$k^{*0}*\mathbf1=\mathbf1$. Inequality
\eqref{eq:volterra-series-assumption} reads
\begin{equation}\label{eq:stability-convolution}
 D\le D(0)\mathbf1+k*D.
\end{equation}
Substituting \eqref{eq:stability-convolution} into its right-hand side gives
\[
 D\le D(0)(\mathbf1+k*\mathbf1)+k^{*2}*D.
\]
More generally, for every integer $n\ge1$,
\begin{equation}\label{eq:stability-finite-iteration}
 D(t)\le D(0)\sum_{j=0}^{n-1}(k^{*j}*\mathbf1)(t)
             +(k^{*n}*D)(t),
\end{equation}
where
\[
 (k^{*j}*\mathbf1)(t)
 =\frac{(C'\sqrt\pi)^j t^{j/2}}{\Gamma(1+j/2)}.
\]
%
%
To control the remainder, we have that
\begin{equation}\label{eq:stability-iteration-remainder}
 0\le(k^{*n}*D)(t)
 \le\norm{D}_{L^\infty(0,T)}
       \frac{(C'\sqrt\pi)^nT^{n/2}}{\Gamma(1+n/2)},
 \qquad 0\le t\le T.
\end{equation}
Write $A=C'\sqrt{\pi T}$. The numerical majorants split into
\[
 \frac{A^{2m}}{\Gamma(1+m)}=\frac{A^{2m}}{m!},
 \qquad
 \frac{A^{2m+1}}{\Gamma(m+3/2)}.
\]
The ratios of successive terms in these two sequences are, respectively,
$A^2/(m+1)$ and $A^2/(m+3/2)$, both tending to zero.
Thus both numerical series converge, and their terms tend to zero.
Consequently, the remainder $(k^{*n}*D)(t)$ in
\eqref{eq:stability-iteration-remainder} tends to zero uniformly in
$t\in[0,T]$, and the
series $\sum_{j=0}^{n-1}(k^{*j}*\mathbf1)(t)$ converges uniformly
on $[0,T]$.
Letting $n\to\infty$ in \eqref{eq:stability-finite-iteration} now yields
\begin{equation}\label{eq:stability-series-bound}
 D(t)\le D(0)\sum_{j=0}^\infty
 \frac{(C'\sqrt\pi)^j t^{j/2}}{\Gamma(1+j/2)}.
\end{equation}
\end{proof}

We now combine Lemma \ref{lem:volterra-series} with the drift-difference
estimate \eqref{eq:driftdiff} to compare two nonlinear density curves.

\begin{lemma}[Uniqueness of nonlinear mild solutions]\label{lem:nonlinear}
Let $\rho,\widetilde \rho$ be probability-density solutions with the same initial
condition, bounded in $L^\infty$ on every finite time interval, satisfying
\begin{equation}\label{eq:nonlinearmild}
 \rho_t=P_t\rho_0-\int_0^t\diver P_{t-s}(\rho_sb[\rho]_s)\dd s.
\end{equation}
Then $\rho=\widetilde \rho$.
\end{lemma}
\begin{proof}
Fix $T$, and let $A_T$ bound the $\mathcal E$ norms of both solutions $\rho$ and $\widetilde \rho$,
$B_T$ bound their drifts $b[\rho]$ and $b[\widetilde \rho]$, and
$D(t)=\norm{\rho_t-\widetilde \rho_t}_{\mathcal E}$.
The decomposition
\[
 \rho_sb[\rho]_s-\widetilde \rho_sb[\widetilde \rho]_s
 =(\rho_s-\widetilde \rho_s)b[\rho]_s+
 \widetilde \rho_s(b[\rho]_s-b[\widetilde \rho]_s)
\]
and \eqref{eq:driftdiff} imply
\[
 \norm{\rho_sb[\rho]_s-\widetilde \rho_sb[\widetilde \rho]_s}_{\mathcal E}
 \le B_TD(s)+CA_T\chi\int_0^sD(r)\dd r.
\]
Estimate \eqref{eq:heat} gives
\begin{equation}\label{eq:volterra}
 D(t)\le C_T\int_0^t(t-s)^{-1/2}
 \left(D(s)+\int_0^sD(r)\dd r\right)\dd s.
\end{equation}
By Tonelli's theorem,
\[
 \int_0^t(t-s)^{-1/2}\int_0^sD(r)\dd r\dd s
 =2\int_0^t(t-r)^{1/2}D(r)\dd r
 \le2T\int_0^t(t-r)^{-1/2}D(r)\dd r.
\]
Thus \eqref{eq:volterra} implies
\begin{equation}\label{eq:nonlinear-zero-volterra}
 D(t)\le C_T(1+2T)\int_0^t(t-s)^{-1/2}D(s)\dd s.
\end{equation}
Since the two initial densities coincide, $D(0)=0$.
Applying Lemma \ref{lem:volterra-series} to
\eqref{eq:nonlinear-zero-volterra} with $C'=C_T(1+2T)$ yields
\[
 0\le D(t)\le D(0)\sum_{j=0}^\infty
 \frac{(C'\sqrt\pi)^j t^{j/2}}{\Gamma(1+j/2)}=0.
\]
As $T$ is arbitrary, uniqueness holds globally.
\end{proof}

\subsection{Proof of the main Theroem \ref{thm:main}}
Let $X$ be the another strong solution of \eqref{eq:mv} with density $\widehat\rho$ as in Definition \ref{def:class}.
By Lemma \ref{lem:memory}, $b[\widehat\rho]$ is bounded.
It\^o's formula shows that $\widehat\rho$ satisfies
$\partial_t\widehat\rho=\Delta\widehat\rho
-\diver(\widehat\rho b[\widehat\rho])$ in the weak sense,
with initial density $\rho_0$.
For $q=1,\infty$, \eqref{eq:heat} implies
\begin{equation}\label{eq:candidate-duhamel-bound}
 \left\|\int_0^t\diver P_{t-s}
       (\widehat\rho_s b[\widehat\rho]_s)\dd s\right\|_q
 \le 2C\sqrt t\,
 \esssup_{s\le T}\norm{\widehat\rho_s b[\widehat\rho]_s}_q.
\end{equation}
Since the weak solutions and mild
solutions are equivalent, so almost surely,
\begin{equation}\label{eq:candidate-mild}
 \widehat\rho_t=P_t\rho_0
 -\int_0^t\diver P_{t-s}
       (\widehat\rho_s b[\widehat\rho]_s)\dd s.
\end{equation}
Lemma \ref{lem:nonlinear} then identifies $\widehat\rho=\rho$.

\begin{proof}[Proof of Theorem \ref{thm:main}]
Take the global deterministic solution $\rho,w$ from Proposition
\ref{prop:pdeinput} and freeze $b=\chi K*w$. Lemmas \ref{lem:memory} and Theorem
\ref{lem:frozen} construct a global strong solution $X$ of the frozen equation on the prescribed
space with the given $X_0,W$. Proposition \ref{prop:identify} identifies
$\Law(X_t)=\rho_t(x)\dd x$. Substitution of \eqref{eq:memory} makes the frozen
equation exactly \eqref{eq:mv}, proving existence as in Theorem \ref{thm:main} (i).

For any other strong solution defined as in Definition \ref{def:class}, the preceding arguments show that its marginal density is also $\rho$.
Both drifts are therefore the same deterministic function $b$.
Theorem \ref{lem:frozen} gives pathwise uniqueness when the initial random
variable and Brownian motion coincide. 

Boundedness of the drift gives the pathwise estimate
\[
 \sup_{t\le T}|X_t|\le|X_0|+B_TT+\sqrt2\sup_{t\le T}|W_t|<\infty
 \quad\text{almost surely}.
\]
This proves nonexplosion without a moment assumption on the initial law.
If additionally $\int|x|^2\rho_0(x)\dd x<\infty$, then $\E|X_0|^2<\infty$.
Using $(a+b+c)^2\le3(a^2+b^2+c^2)$ and Doob's inequality yields
\begin{equation}\label{eq:moment}
 \E\sup_{t\le T}|X_t|^2
 \le3\E|X_0|^2+3B_T^2T^2+48T<\infty.
\end{equation}
Indeed, $\E\sup_{t\le T}|W_t|^2\le4\E|W_T|^2=8T$.
The moment estimate is asserted only under the additional second-moment
condition. The stability conclusions in part (iv) follow from Proposition
\ref{prop:stability} and Lemma \ref{lem:pathstability}, proved below.
Since $T$ is arbitrary, well-posedness is global.
\end{proof}

\section{Stability and general signal parameters}
\subsection{Continuous dependence on the initial density}
Keeping the initial difference and applying Lemma \ref{lem:volterra-series} give the following
continuous-dependence estimate, which will subsequently control the
difference between the corresponding drifts.

\begin{proposition}[Density stability]\label{prop:stability}
Let $\rho_0,\widetilde \rho_0$ satisfy \eqref{eq:data}. For each fixed $T$, there is a finite constant
$C_T$, depending on $\chi,T$ and the $\mathcal E$ bounds of both solutions of \eqref{eq:pde}
on $[0,T]$, such that
\begin{equation}\label{eq:stability}
 \esssup_{t\le T}\norm{\rho_t-\widetilde \rho_t}_{\mathcal E}
 \le C_T\norm{\rho_0-\widetilde \rho_0}_{\mathcal E}.
\end{equation}
Thus the solution map is continuous on families with uniform finite-time
density bounds.
\end{proposition}
\begin{proof}
Writing
$D(t)=\norm{\rho_t-\widetilde \rho_t}_{\mathcal E}$. Following the same procedures in Lemma \ref{lem:nonlinear}, we obtain that for $t\le T$,
\[
 D(t)\le D(0)+C'\int_0^t(t-s)^{-1/2}D(s)\dd s.
\]
Lemma \ref{lem:volterra-series} therefore gives
\eqref{eq:stability-series-bound}. Taking the essential supremum yields
\eqref{eq:stability} with
\[
 C_T=\sum_{j=0}^\infty
 \frac{(C'\sqrt\pi)^j T^{j/2}}{\Gamma(1+j/2)}<\infty.
\]
\end{proof}

To pass from density stability to trajectory stability, we compare
solutions driven by the same Brownian motion. The common noise cancels
upon subtraction, leaving a spatial increment of the drift and a
difference between the two drifts. The log-Lipschitz estimate controls
the spatial increment, while Proposition \ref{prop:stability} controls
the drift difference; the Bihari--Osgood comparison then gives the
following path estimate.

\begin{lemma}[Path stability under coupling with the same Brownian motion]\label{lem:pathstability}
Fix $T<\infty$. Let the deterministic drifts $b,\widetilde b$ be bounded
on $[0,T]\times\R^2$, and assume
\begin{equation}\label{eq:path-spatial-modulus}
 |b_t(x)-b_t(y)|\le L_T\omega(|x-y|).
\end{equation}
Suppose $X,\widetilde X$ solve, on the same filtered probability space,
\begin{align*}
 X_t&=X_0+\sqrt2W_t+\int_0^t b_s(X_s)\dd s,\\
 \widetilde X_t&=\widetilde X_0+\sqrt2W_t+
 \int_0^t\widetilde b_s(\widetilde X_s)\dd s,
\end{align*}
where $X_0,\widetilde X_0$ are $\mathcal F_0$-measurable and $W$ is the
same two-dimensional Brownian motion. Set
\begin{equation}\label{eq:path-error-data}
 \beta_T=\int_0^T\norm{b_s-\widetilde b_s}_\infty\dd s,
 \qquad a_T=|X_0-\widetilde X_0|+\beta_T.
\end{equation}
Let $H(r)=\int_1^r\dd v/\omega(v)$ and define
\begin{equation}\label{eq:path-comparison-function}
 \Psi_{L,T}(a)=\begin{cases}
 H^{-1}(H(a)+LT),&a>0,\\0,&a=0.
 \end{cases}
\end{equation}
Then almost surely,
\begin{equation}\label{eq:path-general-bound}
 \sup_{0\le t\le T}|X_t-\widetilde X_t|\le\Psi_{L_T,T}(a_T).
\end{equation}
The function $\Psi_{L,T}$ is increasing and continuous at zero.
In particular, on the event $0<a_T<\exp(1-e^{L_TT})$,
\begin{equation}\label{eq:path-explicit-bound}
 \sup_{t\le T}|X_t-\widetilde X_t|
 \le e^{1-e^{-L_TT}}a_T^{e^{-L_TT}}.
\end{equation}

If, furthermore, $X,\widetilde X$ are the McKean--Vlasov strong solutions, as defined in Definition \ref{def:class}, with initial densities $\rho_0$ and $\widetilde \rho_0$ resp., which both satisfy \eqref{eq:data}, then a deterministic
constant $Q_T<\infty$ exists such that
\begin{equation}\label{eq:path-density-bound}
 \sup_{t\le T}|X_t-\widetilde X_t|
 \le\Psi_{L_T,T}\left(|X_0-\widetilde X_0|+
 Q_T\norm{\rho_0-\widetilde \rho_0}_{\mathcal E}\right).
\end{equation}
The constants depend on $\chi,T$ and finite-time density bounds.
Consequently, on families with uniform density bounds, convergence of the
initial densities in $\mathcal E$ and convergence in probability (respectively,
almost surely) of initial random variables coupled with the same Brownian
motion imply convergence in probability (respectively, almost surely) of
the paths in $C([0,T];\R^2)$.
\end{lemma}
\begin{proof}
\medskip\noindent\textbf{Step 1: Cancellation of the common noise.}
On an event of probability one where both integral equations hold for every
time, subtraction gives
\begin{equation}\label{eq:path-noise-cancellation}
 X_t-\widetilde X_t=X_0-\widetilde X_0+
 \int_0^t[b_s(X_s)-\widetilde b_s(\widetilde X_s)]\dd s.
\end{equation}
Decompose the integrand as
\begin{equation}\label{eq:path-drift-splitting}
 b_s(X_s)-\widetilde b_s(\widetilde X_s)
 =[b_s(X_s)-b_s(\widetilde X_s)]+
 [b_s(\widetilde X_s)-\widetilde b_s(\widetilde X_s)].
\end{equation}
Apply \eqref{eq:path-spatial-modulus} to the spatial increment in
\eqref{eq:path-drift-splitting} and bound the drift difference by
$\norm{b_s-\widetilde b_s}_\infty$. Substitution into
\eqref{eq:path-noise-cancellation} gives
\begin{equation}\label{eq:path-pointwise-comparison}
 |X_t-\widetilde X_t|\le|X_0-\widetilde X_0|+
 \int_0^t\norm{b_s-\widetilde b_s}_\infty\dd s+
 L_T\int_0^t\omega(|X_s-\widetilde X_s|)\dd s.
\end{equation}

\medskip\noindent\textbf{Step 2: Bihari--Osgood applied to the path supremum.}
Let $q(t)=\sup_{0\le r\le t}|X_r-\widetilde X_r|$.
It is continuous and nonnegative. Taking the supremum in
\eqref{eq:path-pointwise-comparison} and using monotonicity
of $\omega$ and nonnegativity of the integral terms gives
\begin{equation}\label{eq:path-supremum-inequality}
 q(t)\le a_T+L_T\int_0^t\omega(q(s))\dd s.
\end{equation}
For each fixed sample path, $a_T$ is a nonnegative constant. If $a_T>0$,
Applying \eqref{eq:Bihari} to \eqref{eq:path-supremum-inequality} gives
\begin{equation}\label{eq:path-bihari-comparison}
 q(t)\le H^{-1}(H(a_T)+L_Tt)\le H^{-1}(H(a_T)+L_TT).
\end{equation}
If $a_T=0$, Osgood's criterion gives $q\equiv0$. Together with \eqref{eq:path-bihari-comparison}, this proves
\eqref{eq:path-general-bound}.

To verify the domain of the inverse, explicitly
\begin{equation}\label{eq:path-H-inverse}
 H(r)=\begin{cases}
 -\log(1-\log r),&0<r\le1,\\\log r,&r\ge1,
 \end{cases}
 \qquad
 H^{-1}(z)=\begin{cases}
 \exp(1-e^{-z}),&z\le0,\\e^z,&z\ge0.
 \end{cases}
\end{equation}
The range of $H$ is all of $\R$, so the comparison is meaningful for every
$a_T>0$. Since $H$ and its inverse are increasing, so is $\Psi_{L,T}$.
As $a\downarrow0$, $H(a)+LT\to-\infty$, so $\Psi_{L,T}(a)\to0$.
If $a<\exp(1-e^{LT})$, then $H(a)+LT<0$, and the branch $z\le0$ in \eqref{eq:path-H-inverse} gives
\begin{equation}\label{eq:path-small-data-modulus}
 \Psi_{L,T}(a)=\exp\left(1-(1-\log a)e^{-LT}\right)
 =e^{1-e^{-LT}}a^{e^{-LT}}.
\end{equation}
Combining \eqref{eq:path-small-data-modulus} with
\eqref{eq:path-general-bound} proves \eqref{eq:path-explicit-bound}.

\medskip\noindent\textbf{Step 3: Controlling drift errors by the initial densities.}
In the McKean--Vlasov setting the marginal densities are $\rho,\widetilde \rho$,
and $b=b[\rho]$, $\widetilde b=b[\widetilde \rho]$.
Set $D_0=\norm{\rho_0-\widetilde \rho_0}_{\mathcal E}$.
Proposition \ref{prop:stability} gives $D(s)\le C_TD_0$ for almost every
$s\le T$. Lemma \ref{lem:memory} therefore yields
\begin{equation}\label{eq:path-drift-density-error}
 \norm{b_s-\widetilde b_s}_\infty
 \le C\chi\int_0^s e^{-(s-r)}D(r)\dd r
 \le C\chi C_TD_0(1-e^{-s}).
\end{equation}
Integrating \eqref{eq:path-drift-density-error} over $[0,T]$ gives
\begin{equation}\label{eq:path-integrated-drift-error}
 \beta_T\le C\chi C_T(T-1+e^{-T})D_0=:Q_TD_0.
\end{equation}
Here $T-1+e^{-T}=\int_0^T(1-e^{-s})\dd s\ge0$.
Substituting \eqref{eq:path-integrated-drift-error} into
\eqref{eq:path-general-bound} and using monotonicity of $\Psi_{L_T,T}$
proves \eqref{eq:path-density-bound}.

\medskip\noindent\textbf{Step 4: The convergence assertions.}
For example, suppose $\rho_0^{(n)}\to \rho_0$ in $\mathcal E$ and
$X_0^{(n)}\to X_0$ in probability. Use the same Brownian motion for all
solutions, and assume that
$\sup_n\esssup_{s\le T}$ $\|\rho_s^{(n)}\|_{\mathcal E}$ and $\esssup_{s\le T}\norm{\rho_s}_{\mathcal E}$ are finite. The proofs of Lemma
\ref{lem:memory} and Proposition \ref{prop:stability} then give constants
$L_T,Q_T$ independent of $n$. Set
\begin{equation}\label{eq:path-sequence-errors}
 A_n=|X_0^{(n)}-X_0|+Q_T\norm{\rho_0^{(n)}-\rho_0}_{\mathcal E},
 \qquad Z_n=\sup_{t\le T}|X_t^{(n)}-X_t|.
\end{equation}
By \eqref{eq:path-sequence-errors}, $A_n\to0$ in probability, while
\eqref{eq:path-density-bound} gives $Z_n\le\Psi_{L_T,T}(A_n)$.
For any $\varepsilon>0$, continuity at zero gives a $\delta>0$ with
$\Psi_{L_T,T}(\delta)<\varepsilon$. Therefore the monotonicity of $\Psi_{L_T,T}$ yields that
\begin{equation}\label{eq:path-probability-convergence}
 \Prob(Z_n>\varepsilon)\le\Prob(A_n>\delta)\longrightarrow0 \text{ as } n \longrightarrow \infty.
\end{equation}
If the initial random variables converge almost surely, then $A_n\to0$ almost surely, and thus $Z_n\to0$ almost surely. 
\end{proof}

\subsection{General parameters \texorpdfstring{$\tau,\delta>0$}{tau, delta > 0}}
If the intermediate field satisfies $\tau\partial_tw+\delta w=\rho$, then
\begin{equation}\label{eq:general}
 w_t=\frac1\tau\int_0^t e^{-\delta(t-s)/\tau}\rho_s\dd s.
\end{equation}
The corresponding stochastic equation becomes
\[
 \dd X_t=\frac\chi\tau\left[\int_0^t e^{-\delta(t-s)/\tau}
 (K*\rho_s)(X_t)\dd s\right]\dd t+\sqrt2\dd W_t.
\]
The representation \eqref{eq:general} changes the temporal weight in
the drift but preserves its spatial modulus and the estimates needed
for density comparison. Combining these observations with the mass
rescaling in Proposition \ref{prop:pdeinput} extends the main result to
general positive signal parameters.

\begin{corollary}
For arbitrary fixed $\tau,\delta,\chi>0$ and initial data satisfying \eqref{eq:data}, the conclusions of Theorem
\ref{thm:main} remain valid.
\end{corollary}
\begin{proof}
As in Proposition \ref{prop:pdeinput}, the rescaling
$u=\chi\rho$, $z=\chi w$ transforms the deterministic system into the
model of \cite{2025-JEE-XiangYang} with parameters $\tau,\delta$ and initial mass
$\int_{\R^2}u_0\dd x=\chi$. Its global existence theorem applies to every
initial mass, and hence to every $\chi>0$.
In Lemma \ref{lem:memory}, replace the memory weight by
$\tau^{-1}e^{-\delta(t-s)/\tau}$. The finite-time estimates then have
constants depending additionally on $\tau,\delta$, and the remaining
arguments apply without change.
\end{proof}

\section*{Conflicts of interests}
The authors declare no conflict of interests.\\

\noindent
{\bf\Large Acknowledgement:} This work is supported in part by the NSFC Grant No.
12571164 and the Jiangsu Provincial Scientific Research Center of Applied Mathematics under Grant No. BK20233002.

\end{document}